\documentclass[10pt]{article}
\usepackage{amsfonts}
\usepackage{bbm}
\usepackage{bm}
\usepackage{mathrsfs}
\usepackage[reqno]{amsmath}
\usepackage{amssymb,amsthm,upref,amscd}
\usepackage{latexsym}
\usepackage[usenames,dvipsnames]{color}
\usepackage{enumitem}
\usepackage[colorlinks=true,linkcolor=Red,citecolor=Green]{hyperref}

\textwidth 155 mm \textheight 220mm \theoremstyle{plain}

\makeatletter
\@addtoreset{equation}{section}

\makeatother

\newtheorem{theorem}{Theorem}[section]

\newtheorem{lemma}[theorem]{Lemma}
\newtheorem{proposition}[theorem]{Proposition}

\newtheorem{remark}[theorem]{Remark}

\def\R{\mathbb{R}}

\begin{document}
\pagestyle{plain}
\title{\fontsize{18}{22}\selectfont An analytic branch and uniqueness of normalized ground states for a nonlinear Schr\"odinger equation}
\author{%
  Chengcheng Wu\thanks{School of Mathematical Sciences, Shanxi University,
    Taiyuan 030006, China. Email: wuchengcheng@amss.ac.cn}
  \and
  Weiwei Wu\thanks{School of Mathematical Sciences, Capital Normal University,
    Beijing 100048, China. Email: 2230501002@cnu.edu.cn}
}
\date{}
\maketitle

\begin{abstract}
\normalsize
We study the uniqueness of positive radial normalized ground states for the nonlinear Schr\"odinger equation
\begin{equation*}
\begin{cases}
-\Delta u + \lambda u = h(|x|)|u|^{p-2}u \quad \text{in } \mathbb{R}^N, \quad N\ge 2,  \\
u(x)\to 0 \quad \text{as } |x|\to +\infty.
\end{cases}
\end{equation*}  Using a frequency-dependent Bessel profile, we prove that the branch of
positive radial solutions of Morse index one is real analytic in
$H^1(\mathbb R^N)\cap L^\infty(\mathbb R^N)$. We use this analyticity to show that the set of masses \(c>0\) for which
positive radial normalized ground states are not unique is discrete and
that the standing wave associated with each positive normalized ground state
is orbitally stable. 


\end{abstract}



\section{Introduction}

In this paper, we investigate the uniqueness of positive radial normalized ground states for the nonlinear Schr\"odinger equation
\begin{equation}\label{eq:stationary-nls}
\begin{cases}
-\Delta u+\lambda u=h(|x|)|u|^{p-2}u \quad \text{in }\R^N, \quad N\ge 2, \\ u(x)\to 0 \quad \text{as }|x|\to\infty.
\end{cases}
\end{equation}
Here $\lambda>0$ and $2<p<2^*$, with $2^*=2N/(N-2)$ if $N\ge 3$ and $2^*=\infty$ if $N=2$. 

The energy functional associated with \eqref{eq:stationary-nls} is given by
\[
    E(u):=\frac12\int_{\R^N}|\nabla u|^2\,dx
         -\frac1p\int_{\R^N}h(|x|)|u|^p\,dx.
\]
For \(c>0\), let
\[
    S_c:=\left\{u\in H^1(\R^N):\int_{\R^N}|u|^2\,dx=c\right\}.
\] A function $u\in S_c$ is called a normalized
ground state if it minimizes $E$ on $S_c$. 

A solution \(u\) of \eqref{eq:stationary-nls} corresponds to a standing wave
\(\psi(t,x)=e^{i\lambda t}u(x)\) of the time-dependent equation
\begin{equation}\label{eq:time-dependent-nls}
i\partial_t\psi+\Delta\psi+h(|x|)|\psi|^{p-2}\psi=0,\quad(t,x)\in\R\times\R^N.
\end{equation}
It appears in quantum mechanics, which reveals the basic laws of material motion in the microscopic physical world; see \cite{MR695535}.   

Over the past decades, the existence of normalized solutions to nonlinear
Schr\"odinger equations has been extensively studied; see, for instance,
\cite{MR3639521,MR4232669,MR677997,MR5072694,%
      MR3943304,MR1430506,MR4476243,MR4150876,%
      MR4493269,MR4701352,MR4107073,MR4096725,%
      MR4433054}
and the references therein.
A natural question is whether normalized ground states with a prescribed mass are unique.

Hajaiej and Song \cite{MR4880218} presented two methods for proving uniqueness of normalized ground states.
In the first method, they showed under suitable hypotheses that the
derivative of the radial profile with respect to the frequency changes
sign at most once as the radius varies.
They used this sign-change property to rule out a vanishing mass
derivative along the global solution branch, which yields strict
monotonicity of the mass and hence uniqueness of positive normalized
ground states on that branch. For \eqref{eq:stationary-nls} under the assumptions of
\cite[Theorem~1.1]{MR4880218}, the
second method showed that the constrained energy infimum is differentiable
at a given mass if and only if the positive normalized ground state is unique.
Since the constrained energy infimum is strictly decreasing, it is
differentiable almost everywhere, and hence \eqref{eq:stationary-nls} has a unique
positive radial normalized ground state for almost every mass. For nonlinear Schr\"odinger equations on noncompact metric graphs,
Dovetta, Serra and Tilli \cite{MR4132757} showed that
ground states with the same mass have the same Lagrange multiplier,
except for at most countably many masses.

More precise information on the masses at which uniqueness may fail can be
obtained by exploiting the real analyticity of the mass function along a solution branch.
For the double-power nonlinear Schr\"odinger equation, 
\begin{equation}
-\Delta u +\lambda u= u^{q-1}-u^{p-1},\quad \text{in }\mathbb{R}^N, \quad N\ge2,
\end{equation}
with $p>q>2$, Lewin and Rota~Nodari~\cite{MR4171857} showed that the mass of the positive radial solution is a
real-analytic function of the frequency $\lambda$.
They also studied the asymptotic behavior of this function and its first
derivative at both endpoints of the frequency interval.
For all but finitely many masses, the positive radial minimizer is unique
whenever it exists. For a quasilinear Schr\"odinger equation, Wu, Liu, and Tang
\cite{WuTangAnalyticBranches} proved that the rescaled positive radial
solution branch is real analytic in a weighted H\"older space. Inspired by \cite{WuTangAnalyticBranches}, we also use the abstract theorem established in \cite[Theorem~1.3]{WuTangAnalyticBranches} to study the uniqueness of normalized ground states for \eqref{eq:stationary-nls}.

We introduce the following conditions on $h$.
\begin{enumerate}
    \item[$(H_1)$] \(h\in C^1([0,\infty))\cap L^\infty([0,\infty))\) and \(h>0\) on \([0,\infty)\).
    \item[$(H_2)$] \(h(r)\) and \(rh'(r)/h(r)\) are nonincreasing on \((0,\infty)\), with
$$\theta:=\lim_{r\to\infty}rh'(r)/h(r)>-2.$$
\item[$(H_3)$] \(\sup_{r>0}r^{-\theta}h(r)<\infty\).
\end{enumerate}

Under the assumptions $(H_1)$--$(H_3)$ and $2<p<2+(2\theta+4)/N$,
it follows from \cite[Theorem~2.1]{MR4880218} that, for any
\(\lambda>0\), \eqref{eq:stationary-nls} has a unique positive
radial solution \(u_\lambda\) with Morse index one.
Furthermore, \(u_\lambda\) is non-degenerate in the radial class. Several frequencies may correspond to solutions with the same mass, so uniqueness at a fixed frequency does not imply uniqueness of normalized
ground states.

If \(p\) is not an even integer, the map \(t\mapsto |t|^{p-2}t\) is not
real analytic at zero. Since the positive cone of \(H^1(\mathbb R^N)\) has empty interior, the positivity of \(u_\lambda\) does not supply the open neighborhood
needed to apply the analytic implicit function theorem directly to
\eqref{eq:stationary-nls}. To overcome this difficulty, Dancer \cite{MR1962054} and Ackermann and Dancer \cite{MR3498876} introduced suitably weighted function spaces. Under their assumptions in \cite{MR3498876, MR1962054}, each positive solution lies in the interior of the positive cone of the weighted space, and the associated superposition operator is real analytic in a neighborhood of that solution. Wu, Liu, and Tang \cite{WuTangAnalyticBranches} used a change of variables
and a rescaling to reduce the quasilinear equation to a semilinear equation at
unit frequency. They then divided the rescaled profile by a fixed reference
profile with the same exponential decay rate and applied the analytic
implicit function theorem to the resulting equation in a weighted H\"older space.

As in \cite{WuTangAnalyticBranches}, setting
\(v_\lambda(y):=\lambda^{-1/(p-2)}u_\lambda(y/\sqrt{\lambda})\)
transforms \eqref{eq:stationary-nls} into the unit-frequency equation
\[
    -\Delta v_\lambda+v_\lambda
    =h(|y|/\sqrt{\lambda})|v_\lambda|^{p-2}v_\lambda
    \quad\text{in }\R^N.
\] 
However, the $C^1$ regularity of $h$ assumed in $(H_1)$ is insufficient
to ensure that $h(|y|/\sqrt{\lambda})$ is real analytic in
$\lambda$.  Thus the rescaling argument of \cite{WuTangAnalyticBranches} cannot be applied
directly to prove real analyticity.
By Lemma~\ref{lem:solution-decay-and-regularity} $(iii)$ and \eqref{eq:bessel-tail},
\(u_\lambda\) decays exponentially at rate \(\sqrt{\lambda}\).
A key ingredient in our approach is the positive Bessel profile
\(\Phi_{\sqrt{\lambda}}\), which satisfies \eqref{eq:bessel-profile-ode}
with \(k=\sqrt{\lambda}\).
For each \(\lambda>0\), \(u_\lambda\) and this reference profile have
the same exponential decay rate as \(r\to\infty\).

We first prove the real analyticity of the positive solution branch \(\lambda\mapsto u_\lambda\). 

\begin{theorem}\label{thm:analytic-solution-branch}
Assume that $(H_1)$--$(H_3)$ hold and that \(2<p<2+(2\theta+4)/N\).
Then the map
\[
    \lambda\mapsto u_\lambda
    \in H^1(\R^N)\cap L^\infty(\R^N)
\]
is real analytic on $(0,\infty)$.
\end{theorem}

We introduce the mass and energy along the branch by
\[
q(\lambda):=|u_\lambda|_2^2,\quad e(\lambda):=E(u_\lambda), \quad \lambda >0.
\]
Let
\[
    \Sigma:=\left\{c>0:\ \exists\,\lambda_1,\lambda_2>0,\
      \lambda_1\ne\lambda_2,\ q(\lambda_1)=q(\lambda_2)=c,\
      e(\lambda_1)=e(\lambda_2)\right\}.
\] 
We can apply \cite[Theorem 1.3]{WuTangAnalyticBranches} to prove the following theorem.

\begin{theorem}\label{thm:discrete-exceptional-masses}
Assume that $(H_1)$--$(H_3)$ hold and that \(2<p<2+(2\theta+4)/N\).
Then \(\Sigma\) is discrete in \((0,\infty)\).
\end{theorem}

\begin{remark}\label{rem:exceptional-masses}
If \(h\) is a positive constant, a simple rescaling and radial uniqueness \cite{MR969899} yield
\[
    u_\lambda(x)=\lambda^{1/(p-2)}u_1(\sqrt{\lambda}\,x).
\]
A direct computation shows that
\[
q(\lambda)=\lambda^{2/(p-2)-N/2}q(1).
\]
Noting that \(p<2+4/N\), we conclude that \(q\) is strictly increasing
and hence \(\Sigma=\varnothing\).
\end{remark}

Using the variational approach of Cazenave and
Lions~\cite{MR677997}, Hajaiej and Song~\cite[Remark~1.3]{MR4880218}
proved the weak stability of standing waves associated
with positive normalized ground states of \eqref{eq:stationary-nls}.
They further observed that weak stability is equivalent to true
orbital stability (in the sense of \cite[p.~370]{MR2465996})
when the positive normalized ground state is unique. More generally, Stuart~\cite[p.~370]{MR2465996}
observed that true orbital stability follows from weak stability 
if the orbit of a constrained minimizer is
separated by a positive distance from the set of constrained minimizers outside this orbit. We use the real analyticity obtained in Theorem \ref{thm:analytic-solution-branch} to
establish this separation and thereby prove the orbital stability of the
standing wave associated with each positive normalized ground state of
\eqref{eq:stationary-nls}, without requiring the uniqueness of normalized ground states.

For simplicity, we assume that $h$ is nonconstant. Let $u$ be a positive normalized ground state of
\eqref{eq:stationary-nls} on $S_c$.
We define the orbit of $u$ by
\[
\mathcal G_u:=
\{e^{i\vartheta}u:\vartheta\in\mathbb R\}.
\]
The standing wave \(e^{i\lambda t}u\) is said to be orbitally
stable in $H^1(\mathbb R^N;\mathbb C)$ if, for any
$\varepsilon>0$, there exists $\delta>0$ such that, for any
$\psi_0\in H^1(\mathbb R^N;\mathbb C)$ satisfying
\[
\inf_{v\in\mathcal G_u}\|\psi_0-v\|_{H^1}<\delta,
\]
the solution $\psi$ of \eqref{eq:time-dependent-nls} with initial condition
$\psi(0)=\psi_0$ exists for all \(t\geq0\) and satisfies
\[
\sup_{t\geq0}\inf_{v\in\mathcal G_u}
\|\psi(t)-v\|_{H^1}<\varepsilon.
\]
This corresponds to the notion of true orbital stability
in Stuart~\cite[p.~370]{MR2465996}.

\begin{theorem}\label{thm:orbital-stability}
Assume that $(H_1)$--$(H_3)$ hold and that $h$ is nonconstant.
If $
    2<p<2+(2\theta+4)/N$,
then the standing wave associated with each positive normalized ground
state of \eqref{eq:stationary-nls} is orbitally stable in
$H^1(\mathbb R^N;\mathbb C)$.
\end{theorem}

We outline the proof of Theorem~\ref{thm:analytic-solution-branch}.
Fix \(\lambda_0>0\). The difficulty in applying the analytic implicit
function theorem directly to \eqref{eq:stationary-nls} is that
\(u_{\lambda_0}\), though positive, tends to zero at infinity.
An arbitrarily small perturbation of $u_{\lambda_0}$ in \(H^1\cap L^\infty\) can
therefore change its sign far from the origin. 

To use the analyticity
of \(t\mapsto t^{p-1}\) on \((0,\infty)\), we first transform
\(u_\lambda\) into a function that is bounded away from zero.
Let \(r=|x|\) and \(k=\sqrt{\lambda}\). Lemma~\ref{lem:solution-decay-and-regularity}~\((iii)\)
and \eqref{eq:bessel-tail} give
\[
    u_\lambda(r)\sim c_\lambda\Phi_k(r)
    \sim c_\lambda\sqrt{\frac{\pi}{2k}}\,
         r^{-(N-1)/2}e^{-kr}
    \quad\text{as }r\to\infty
\]
for some \(c_\lambda>0\). We therefore divide \(u_\lambda\) by
\(\Phi_k\) for large \(r\). To avoid the singularity of \(\Phi_k\)
at the origin, we use a smooth cutoff \(0\le\eta\le1\) equal to
zero on \([0,1]\) and to one on \([2,\infty)\). Set
\[
    \zeta_k(0):=1,\quad
    \zeta_k(r):=1-\eta(r)+\frac{\eta(r)}{\Phi_k(r)}
    \quad r>0,
\]
and $z_\lambda:=\zeta_k u_\lambda.$
Thus \(z_\lambda=u_\lambda\) for \(r\le1\), and
\(z_\lambda=u_\lambda/\Phi_k\) for \(r\ge2\).
In particular, \(z_\lambda(r)\to c_\lambda>0\) as \(r\to\infty\).
Since \(z_\lambda\) is positive and continuous, we obtain
\(\inf_{\mathbb R^N}z_\lambda>0\).

Set \(k_0:=\sqrt{\lambda_0}\), \(u_0:=u_{\lambda_0}\), and
\(z_0:=\zeta_{k_0}u_0\). Fix \(0<\gamma<(p-2)k_0\) and consider
the weighted spaces \(X_\gamma\), \(Y_\gamma\), and \(Z_\gamma\)
defined in \eqref{eq:weighted-spaces}.
By Lemma~\ref{lem:solution-decay-and-regularity},
we have \(z_0\in Z_\gamma\).
Since \(Z_\gamma\) is continuously embedded in \(L^\infty(\mathbb R^N)\)
and \(\inf_{\mathbb R^N}z_0>0\), there exists a neighborhood
of \(z_0\) in \(Z_\gamma\) such that
\(\inf_{\mathbb R^N}z>0\) for every \(z\) in this neighborhood. For such \(z\), substituting \(u=\zeta_k^{-1}z\) into
\eqref{eq:stationary-nls} with \(\lambda=k^2\) and multiplying
by \(\zeta_k\), we obtain the equivalent equation
\[
    \mathcal F(k,z):=
    \zeta_k(-\Delta+k^2)(\zeta_k^{-1}z)
    -h(|x|)\zeta_k^{-(p-2)}z^{p-1}=0.
\]

We first show that $\mathcal F$ is real analytic from a
neighborhood of $(k_0,z_0)$ in $(0,\infty)\times Z_\gamma$
into $Y_\gamma$, where $0<\gamma<(p-2)k_0$.
Since $\zeta_k^{-1}=\Phi_k$ for $r\ge2$ and
$(-\Delta+k^2)\Phi_k=0$, we have
\[
    \mathcal F(k,z)
    =-\Delta z
    -2\frac{\Phi_k'(r)}{\Phi_k(r)}\partial_r z
    -h(r)\Phi_k(r)^{p-2}z^{p-1}
    \quad\text{for }r\ge2.
\]
Writing $z=c+\phi\in\mathbb R\oplus X_\gamma$, we observe
that the linear part involves only derivatives of $\phi$
for $r\ge2$.
Moreover, $\Phi_k'/\Phi_k$ is bounded there, and
$\Phi_k^{p-2}$ decays exponentially at rate $(p-2)k$.
These properties, together with the boundedness of $h$
and the choice of $\gamma$, ensure that $\mathcal F(k,z)$
belongs to $Y_\gamma$ for $(k,z)$ near $(k_0,z_0)$.
Since $h$ is independent of $k$, the analyticity of the
coefficients follows from the holomorphic dependence of
$\Phi_k$ on $k$ and uniform Bessel asymptotics.
The positive lower bound on $z_0$ and the Banach algebra
property of $Z_\gamma$ allow us to expand $z^{p-1}$
in a convergent binomial series about $z_0$ in $Z_\gamma$.
Combining these properties, we establish the real
analyticity of $\mathcal F$ in
Lemma~\ref{lem:transformed-operator-analyticity}.

Next we prove that $D_z\mathcal F(k_0,z_0)$ is an
isomorphism from $Z_\gamma$ onto $Y_\gamma$.
Let $L_{\lambda_0}$ denote the linearization of
\eqref{eq:stationary-nls} at $u_0$. We have
\[
    D_z\mathcal F(k_0,z_0)[\xi]
    =\zeta_{k_0}L_{\lambda_0}
      (\zeta_{k_0}^{-1}\xi).
\]
Injectivity follows from radial nondegeneracy.
To prove surjectivity, given $f\in Y_\gamma$, we set
$u^*=\zeta_{k_0}^{-1}\xi$ and reduce
$D_z\mathcal F(k_0,z_0)[\xi]=f$ to $   L_{\lambda_0}u^*=u_0f/z_0$. By radial nondegeneracy and the Fredholm alternative,
this equation has a unique solution in
$W^{2,s}_{\rm rad}(\mathbb R^N)\cap H^2_{\rm rad}(\mathbb R^N)$.
Since $\zeta_{k_0}$ grows exponentially, the unweighted
estimates for $u^*$ do not directly imply that
$\xi\in Z_\gamma$.
To overcome this difficulty, in Proposition~\ref{prop:002}
we establish a weighted estimate for $u^*/u_0$ by
integrating its radial equation from infinity.
Applying this estimate with $g=f/z_0$ gives
\[
    \left\|\frac{u^*}{u_0}\right\|_{Z_\gamma}
    \le C\left\|\frac{f}{z_0}\right\|_{Y_\gamma}
    \le C'\|f\|_{Y_\gamma},
\]
where the last inequality follows from $\inf z_0>0$.
By the Banach algebra property of $Z_\gamma$, we obtain
$\xi=z_0(u^*/u_0)\in Z_\gamma$ and $
\|\xi\|_{Z_\gamma}\le C\|f\|_{Y_\gamma}$. 
This proves the desired isomorphism.

The analytic implicit function theorem gives
a real analytic map \(k\mapsto z_{k^2}\) near \(k_0\) such that
\(z_{k_0^2}=z_0\) and \(\mathcal F(k,z_{k^2})=0\). Continuity and local uniqueness
in \(H^1_{\rm rad}\) give \(u_{k^2}=\zeta_k^{-1}z_{k^2}\) near \(k_0\).
Since \(k\mapsto\zeta_k^{-1}\) is real analytic in \(H^1\cap W^{1,\infty}\),
we conclude that \(\lambda\mapsto u_\lambda\) is real analytic in
\(H^1\cap L^\infty\) near every \(\lambda_0>0\).

The paper is organized as follows. Section~\ref{sec:preliminaries} gives some preliminary results.
We prove Theorem~\ref{thm:analytic-solution-branch} in Section~\ref{sec:proof-analyticity},
and Theorems~\ref{thm:discrete-exceptional-masses} and~\ref{thm:orbital-stability}
in Section~\ref{sec:proof-exceptional-masses}.

Throughout this paper, we use the following notation.
For \(1\le t\le\infty\), we denote the usual norm of \(L^t(\R^N)\)
by \(|\cdot|_t\).
Set
\[
    C_b^1(\R^N)
    :=\{u\in C^1(\R^N): |u|_\infty+|\nabla u|_\infty<\infty\}.
\] 
For a function space \(X\) on \(\R^N\), we denote by \(X_{\mathrm{rad}}\)
the subspace of \(X\) consisting of radially symmetric functions.
\(H^{-1}_{\mathrm{rad}}(\R^N)\) is the dual space of
\(H^1_{\mathrm{rad}}(\R^N)\). We denote by \(\langle\cdot,\cdot\rangle\) the duality pairing between
a Banach space and its dual.
For \(R>0\) and \(x\in\R^N\), we define the open ball
\[
    B_R(x):=\{y\in\R^N: |x-y|<R\}.
\] We write \(B_R\) for \(B_R(0)\).
For \(\lambda>0\), we define the norm \(\|\cdot\|_\lambda\) on
\(H^1(\R^N)\) by
\[
    \|u\|_\lambda^2:=\int_{\R^N}(|\nabla u|^2+\lambda |u|^2)\,dx.
\] $C$ denotes a
positive constant whose value may vary from line to line.

\section{Preliminaries}\label{sec:preliminaries}

Let \(\rho\in C^\infty([0,\infty))\) be a nondecreasing function such that
\(\rho(r)=0\) for \(0\le r\le1\) and
\(\rho(r)=r\) for \(r\ge2\).
For \(\gamma>0\), define
\[
\omega_\gamma(x):=e^{\gamma\rho(|x|)}.
\]
For \(N<s<\infty\) and \(\gamma>0\), we define the spaces
\begin{equation}\label{eq:weighted-spaces}
\begin{aligned}
    X_{\gamma}&:=\{\phi:\omega_\gamma\phi\in W^{2,s}_{\rm rad}(\mathbb R^N)\cap H^2_{\rm rad}(\mathbb R^N)\},\\
    Y_{\gamma}&:=\{f:\omega_\gamma f\in L^s_{\rm rad}(\mathbb R^N)\cap L^2_{\rm rad}(\mathbb R^N)\},\\
    Z_{\gamma}&:=\mathbb R\oplus X_{\gamma}.
\end{aligned}
\end{equation}
These spaces are equipped with the norms
$$\|\phi\|_{X_{\gamma}}:=\|\omega_\gamma\phi\|_{W^{2,s}}+\|\omega_\gamma\phi\|_{H^2},$$ $$\|f\|_{Y_{\gamma}}:=|\omega_\gamma f|_s+|\omega_\gamma f|_2,$$
and $$\|c+\phi\|_{Z_{\gamma}}:=|c|+\|\phi\|_{X_{\gamma}}.$$ 

\begin{lemma}\label{lem:weighted-spaces}
The spaces \(X_\gamma\), \(Y_\gamma\), and \(Z_\gamma\) have the following properties.
\begin{enumerate}
\item[(i)] The embeddings
\[
X_\gamma\hookrightarrow W^{2,s}_{\rm rad}(\mathbb R^N)\cap H^2_{\rm rad}(\mathbb R^N)\hookrightarrow C_b^1(\mathbb R^N),
\]
and
\[
Z_\gamma\hookrightarrow L^\infty(\mathbb R^N)
\]
are continuous.

    \item[(ii)] Pointwise multiplication defines continuous bilinear maps
\[
X_\gamma\times X_\gamma\rightarrow X_\gamma,
\]
\[
Z_\gamma\times Z_\gamma\rightarrow Z_\gamma,
\]
and
\[
Y_\gamma\times Z_\gamma\rightarrow Y_\gamma.
\]
\end{enumerate}
\end{lemma}

\begin{proof}
For any multi-index \(\beta\) with \(|\beta|\le2\), we have
\begin{equation}\label{eq:weight-derivatives}
    |D^\beta\omega_\gamma(x)|
    \le C_{\beta,\gamma}\omega_\gamma(x),\quad
    |D^\beta(\omega_\gamma^{-1})(x)|
    \le C_{\beta,\gamma}\omega_\gamma(x)^{-1}.
\end{equation}
Note that $\phi=\omega_{\gamma}^{-1}\omega_{\gamma}\phi$ for $\phi\in X_{\gamma}$. Combining this with \eqref{eq:weight-derivatives}, we obtain
\[
\|\phi\|_{W^{2,s}}+\|\phi\|_{H^2}\le C\|\phi\|_{X_\gamma}.
\]
Part $(i)$ follows from Sobolev embedding and
\(Z_\gamma=\mathbb R\oplus X_\gamma\).

For \(\phi,\psi\in X_\gamma\), by the Leibniz rule, the Sobolev embedding
\(W^{2,s}(\mathbb R^N)\hookrightarrow W^{1,\infty}(\mathbb R^N)\) and $(i)$, we obtain
\begin{equation}\label{eq:x-gamma-product}
\begin{aligned}
    \|\phi\psi\|_{X_\gamma}
    &=\|(\omega_\gamma\phi)\psi\|_{W^{2,s}}
      +\|(\omega_\gamma\phi)\psi\|_{H^2}\\
    &\le C\|\phi\|_{X_\gamma}
        \bigl(\|\psi\|_{W^{2,s}}+\|\psi\|_{H^2}\bigr)\\
    &\le C\|\phi\|_{X_\gamma}\|\psi\|_{X_\gamma}.
\end{aligned}
\end{equation}
For \(z=c+\phi\) and \(w=d+\psi\) in \(Z_\gamma\), we have
$$zw=cd+c\psi+d\phi+\phi\psi.$$ Thus 
\eqref{eq:x-gamma-product} yields
\[
    \|zw\|_{Z_\gamma}\le C\|z\|_{Z_\gamma}\|w\|_{Z_\gamma}.
\]
For \(f\in Y_\gamma\) and \(z\in Z_\gamma\), we obtain by H\"older's inequality and $(i)$ 
\[
\begin{aligned}
    \|fz\|_{Y_\gamma}
    &=|\omega_\gamma fz|_s+|\omega_\gamma fz|_2\\
    &\le|z|_{\infty}\|f\|_{Y_\gamma}
    \le C\|z\|_{Z_\gamma}\|f\|_{Y_\gamma}.
\end{aligned}
\]
\end{proof}

For \(k>0\), let
\[
\Phi_k(r):=r^{-\frac{N-2}{2}}K(k r),\quad r>0.
\]
Here \(K\) is the modified Bessel function of the second kind
of order \((N-2)/2\) and solves the modified Bessel equation
\cite[Appendix~A]{MR4894885}
\[
    t^2K''(t)+tK'(t)
    -\left(t^2+\frac{(N-2)^2}{4}\right)K(t)=0,
    \quad t>0.
\]
Thus
\begin{equation}\label{eq:bessel-profile-ode}
-\Phi_k''-\frac{N-1}{r}\Phi_k'+k^2\Phi_k=0,
\quad r>0.
\end{equation}
By the asymptotics at infinity in \cite[Section~1]{MR3668093},
we obtain
\begin{equation}\label{eq:bessel-tail}
\Phi_k(r)
=\sqrt{\frac{\pi}{2k}}\,r^{-\frac{N-1}{2}}e^{-k r}
  \bigl(1+O(r^{-1})\bigr),\quad
\frac{\Phi_k'(r)}{\Phi_k(r)}
=-k+O(r^{-1}), \quad \text{as}\ r\to\infty.
\end{equation}

Choose \(\eta\in C^\infty([0,\infty))\) such that
\begin{equation}\label{eq:radial-cutoff}
0\le\eta\le1,
\quad
\eta=0\ \text{on }[0,1],
\quad
\eta=1\ \text{on }[2,+\infty).
\end{equation}
Set \(\zeta_k(0)=1\). For \(r>0\), define
\[
\zeta_k(r):=(1-\eta(r))+\eta(r)\Phi_k(r)^{-1}.
\]
Thus we have \(\zeta_k\in C^\infty([0,\infty))\) and \(\zeta_k>0\). Let $$z_\lambda(x):=\zeta_{\sqrt{\lambda}}(|x|)u_\lambda(x)\quad \text{for}\ \lambda>0.$$

\begin{lemma}\label{lem:solution-decay-and-regularity}
Assume that $(H_1)$--$(H_3)$ hold and $2<p<2+(2\theta+4)/N.$ Fix \(\lambda>0\) and set \(k:=\sqrt{\lambda}\).
Then the following hold.

\begin{enumerate}
\item[(i)] $
u_\lambda\in C^2(\mathbb R^N)\cap L^\infty(\mathbb R^N).$

\item[(ii)] For every \(\alpha\in(0,k)\), there exist constants \(C_\alpha,R_\alpha>0\) such that
\[
u_\lambda(r)+|u_\lambda'(r)|\le C_\alpha\Phi_\alpha(r)
\quad\text{for}\ r\ge R_\alpha.
\]

\item[(iii)] There exists \(c_\lambda>0\) such that, for any
\(\gamma\in(0,(p-2)k)\), there exist \(C_\gamma>0\) and \(R_\gamma\ge2\) with
\[
|z_\lambda(r)-c_\lambda|
+|z_\lambda'(r)|
+|z_\lambda''(r)|
\le C_\gamma e^{-\gamma r}
\quad \text{for}\ r\ge R_\gamma.
\]

\item[(iv)] For any \(\gamma\in(0,(p-2)k)\), 
\[
z_\lambda-c_\lambda\in X_{\gamma}.
\]
\end{enumerate}
\end{lemma}

\begin{proof}
Since \(\theta\le0\), we have \(p<2+4/N\) and
\[
    a:=h(|x|)u_\lambda^{p-2}\in L^{\frac{2}{p-2}}(\mathbb R^N).
\]
For \(N\ge3\), decompose \(a=a_1+a_2\) with $a_1=a\,\chi_{\{|a|>1\}}$ and 
$a_2=a\,\chi_{\{|a|\le1\}}$.
\(\chi_A\) denotes the characteristic function of the set \(A\).

Since \(\frac{2}{p-2}>N/2\), we have \(|a_1|^{N/2}\le |a|^{\frac{2}{p-2}}\) and \(|a_2|\le1\).
Moreover,
\[
a_1\in L^{N/2}(\mathbb R^N)
\]
and 
\[
a_2\in L^\infty(\mathbb R^N).
\]
The Brezis--Kato theorem implies \(u_\lambda\in L^t(\mathbb R^N)\) for any \(2\le t<\infty\).
For \(N=2\), this follows directly from Sobolev embedding.
Choose \(r>\max\{N/2,2\}\). Then
\(u_\lambda,h(|x|)u_\lambda^{p-1}\in L^r(\mathbb{R}^N)\). Elliptic regularity gives
\[
    \|u_\lambda\|_{W^{2,r}}
    \le C_{k,r}\bigl(|u_\lambda|_{L^r}
          +|h(|x|)u_\lambda^{p-1}|_{L^r}\bigr).
\]
It follows from Sobolev embedding that $
u_\lambda\in L^\infty(\mathbb R^N).$
Then by elliptic regularity theory,
\(u_\lambda\in C^2(\mathbb R^N)\).
This proves $(i)$.

Fix \(\alpha\in(0,k)\). Since \(u_\lambda(r)\to0\) as \(r\to\infty\) and
\(h\in L^\infty\), there exists \(R_\alpha\ge1\) such that
\[
    h(r)u_\lambda(r)^{p-2}\le k^2-\alpha^2,
    \quad r\ge R_\alpha.
\]
Thus,
\[
    -\Delta u_\lambda+\alpha^2u_\lambda
    =
    \bigl(h(|x|)u_\lambda^{p-2}-(k^2-\alpha^2)\bigr)u_\lambda
    \le0,\quad |x|\ge R_\alpha.
\]
Since \(\Phi_\alpha>0\) satisfies \eqref{eq:bessel-profile-ode} with \(k=\alpha\)
and tends to zero at infinity, we can choose
\(C_\alpha\ge u_\lambda(R_\alpha)/\Phi_\alpha(R_\alpha)\).
Then the maximum principle on the exterior domain gives
\[
    u_\lambda(r)\le C_\alpha\Phi_\alpha(r)
    \quad\text{for all}\, r\ge R_\alpha.
\]

For the derivative estimate, boundedness of \(u_\lambda\) and the equation give
\[
    |\Delta u_\lambda|
    \le\bigl(k^2+\|h\|_{L^\infty([0,\infty))}|u_\lambda|_{\infty}^{p-2}\bigr)u_\lambda
    \le C u_\lambda.
\]
After increasing \(R_\alpha\), we deduce from \eqref{eq:bessel-tail} that
\(\sup_{y\in B_2(x)}\Phi_\alpha(|y|)\le C_\alpha\Phi_\alpha(r)\)
whenever \(|x|=r\ge R_\alpha+2\).
The interior gradient estimate for Poisson's equation
\cite[Theorem~3.9]{MR1814364}, applied on these fixed-radius balls,
therefore yields
\[
\begin{aligned}
    |u_\lambda'(r)|=|\nabla u_\lambda(x)|
    &\le C\bigl(\|u_\lambda\|_{L^\infty(B_2(x))}
          +\|\Delta u_\lambda\|_{L^\infty(B_2(x))}\bigr)\\
    &\le C_\alpha\Phi_\alpha(r).
\end{aligned}
\]
Enlarging \(C_\alpha\) and \(R_\alpha\) if necessary proves $(ii)$.

By the definitions of \(z_\lambda\) and \(\zeta_k\), we have
\(z_\lambda(r)=u_\lambda(r)/\Phi_k(r)\) for \(r\ge2\).
Hence, a direct computation using \eqref{eq:bessel-profile-ode} gives
\begin{equation}\label{eq:normalized-profile-equation}
  -\bigl(\mu_k z_\lambda'\bigr)'
    =
    \mu_k h\,\Phi_k^{p-2}z_\lambda^{p-1},
\end{equation}
where
\[
    \mu_k(r):=r^{N-1}\Phi_k(r)^2 .
\]
Fix \(0<\gamma<(p-2)k\) and choose \(\alpha\in(0,k)\) so that
\[
    (p-1)\alpha-k>\gamma.
\]
Combining $(ii)$ with \eqref{eq:bessel-tail}, we obtain
\[
    0\le
    h(r)\Phi_k(r)^{p-2}z_\lambda(r)^{p-1}
    =
    h(r)\frac{u_\lambda(r)^{p-1}}{\Phi_k(r)}
    \le
    C\frac{\Phi_\alpha(r)^{p-1}}{\Phi_k(r)}
    \le Ce^{-\gamma r},
\]
for all sufficiently large \(r\). 
Moreover, 
\[
\begin{aligned}
    \bigl|\mu_k(r)z_\lambda'(r)\bigr|
    &=r^{N-1}\bigl|\Phi_k(r)u_\lambda'(r)
       -\Phi_k'(r)u_\lambda(r)\bigr|\\
    &\le C r^{N-1}\Phi_k(r)\Phi_\alpha(r)\\
    &\le C e^{-(k+\alpha)r}.
\end{aligned}
\]
For some \(R>0\), we have 
\[
    \frac{\mu_k(s)}{\mu_k(r)}
    \le C e^{-2k(s-r)},
    \quad s\ge r\ge R.
\]
Integrating both sides of \eqref{eq:normalized-profile-equation} from \(r\) to \(+\infty\)
and using \(\mu_k(s)z_\lambda'(s)\to0\) as \(s\to+\infty\), we get
\[
\begin{aligned}
    0\le z_\lambda'(r)
    &=\int_r^\infty
      \frac{\mu_k(s)}{\mu_k(r)}
      \frac{h(s)u_\lambda(s)^{p-1}}{\Phi_k(s)}\,ds\\
    &\le C\int_r^\infty e^{-2k(s-r)}e^{-\gamma s}\,ds
    \le C_\gamma e^{-\gamma r}.
\end{aligned}
\]
Thus \(z_\lambda'\in L^1(R,\infty)\). Since \(z_\lambda\) is positive
and increasing on \([R,\infty)\), it converges to a finite limit \(c_\lambda>0\).
Moreover,
\[
    0\le c_\lambda-z_\lambda(r)
    =\int_r^\infty z_\lambda'(s)\,ds
    \le C_\gamma e^{-\gamma r}.
\]
Finally, \(2\Phi_k'/\Phi_k+(N-1)/r\) is bounded for large \(r\),
so the equation \eqref{eq:normalized-profile-equation} implies
\[
    |z_\lambda''(r)|
    \le C|z_\lambda'(r)|
       +\frac{h(r)u_\lambda(r)^{p-1}}{\Phi_k(r)}
    \le C_\gamma e^{-\gamma r}.
\]
Since \(\gamma\in(0,(p-2)k)\) was arbitrary, this proves $(iii)$.

Fix \(N<s<\infty\), \(0<\gamma<(p-2)k\), and choose
\(\alpha_0\in(\gamma,(p-2)k)\).
By $(i)$, we have
\(\omega_\gamma(z_\lambda-c_\lambda)\in C^2(\mathbb R^N)\).
With $(iii)$ and \eqref{eq:weight-derivatives} we obtain,
for \(|x|\) sufficiently large,
\[
    \left|
    D^\beta\bigl(\omega_\gamma(z_\lambda-c_\lambda)\bigr)(x)
    \right|
    \le Ce^{-(\alpha_0-\gamma)|x|},
    \quad|\beta|\le2.
\]
Since \(\alpha_0>\gamma\) and the weighted function is globally \(C^2\), this implies
\[
    \omega_\gamma(z_\lambda-c_\lambda)
    \in W^{2,s}_{\rm rad}(\mathbb R^N)
    \cap H^2_{\rm rad}(\mathbb R^N).
\]
By definition, \(z_\lambda-c_\lambda\in X_{\gamma}\).
This proves $(iv)$.
\end{proof}

\begin{remark}\label{rem:001}
Under $(H_1)$--$(H_3)$, \(\theta\le0\) and \(\theta\le rh'(r)/h(r)\le0\).
Integrating from \(1\) to \(r\ge1\) gives
\begin{equation}\label{eq:radial-weight-lower-bound}
    h(r)\ge h(1)r^\theta,\quad r\ge1.
\end{equation}
In particular, the condition \(2<p<2+(2\theta+4)/N\) implies \(2<p<2^*\), where
\(2^*=2N/(N-2)\) for \(N\ge3\) and \(2^*=\infty\) for \(N=2\).
\end{remark}

For $\lambda>0$ and $u\in  H^1(\R^N)$, set
\[
    J_\lambda(u):=E(u)+\frac\lambda2 |u|_2^2
    =\frac12\|u\|_\lambda^2-\frac1p\int_{\R^N}h(|x|)|u|^p\,dx,
\]
and
\[
    \mathcal N_\lambda:=
    \left\{u\in H^1(\R^N)\setminus\{0\}:
    \|u\|_\lambda^2=\int_{\R^N}h(|x|)|u|^p\,dx\right\}.
\]
Thus \(J_\lambda\in C^2(H^1(\R^N),\R)\).
Set $$d(\lambda):=\inf_{u\in\mathcal N_\lambda}J_\lambda(u).$$

\begin{lemma}\label{lem:nehari-minimization}
Assume that $(H_1)$--$(H_3)$ hold and $2<p<2+(2\theta+4)/N.$
For any fixed \(\lambda>0\), we have the following conclusions.
\begin{enumerate}[label=\textup{(\roman*)}]
\item For any \(u\in H^1(\R^N)\setminus\{0\}\), there exists a unique
\(t_\lambda(u)>0\) such that \(t_\lambda(u)u\in\mathcal N_\lambda\).
Moreover, \(\max_{t>0}J_\lambda(tu)\) is achieved at a unique point
\(t=t_\lambda(u)\).

\item The infimum \(d(\lambda)\) is attained by a unique nonnegative
radial function \(u_\lambda\). Moreover,
\[
    J_\lambda(u_\lambda)=d(\lambda)
    =\inf_{u\in H^1(\R^N)\setminus\{0\}}\max_{t>0}J_\lambda(tu).
\]
\end{enumerate}
\end{lemma}

\begin{proof}
Since $p>2$ and
\[
    J_\lambda(tu)=\frac{t^2}{2}\|u\|_\lambda^2-\frac{t^p}{p}\int_{\R^N}h(|x|)|u|^p\,dx,
\]
$(i)$ is proved by a direct computation.
For \(u\in\mathcal N_\lambda\), we have
\begin{equation}\label{eq:nehari-action-identity}
    J_\lambda(u)=\frac{p-2}{2p}\|u\|_\lambda^2=\frac{p-2}{2p} \int_{\R^N}h(|x|)|u|^p\,dx.
\end{equation}
Sobolev inequalities imply 
\[
    \int_{\R^N}h(|x|)|u|^p\,dx\le C\|u\|_\lambda^p
\]
for some $C>0$. Thus, for $u\in \mathcal{N}_{\lambda}$, we have 
\[
    \inf_{u\in\mathcal N_\lambda}\|u\|_\lambda
    \ge C^{-1/(p-2)}>0.
\]
By $(i)$, \eqref{eq:nehari-action-identity} and the preceding estimate,
we obtain
\[
0<d(\lambda)<\infty.
\]

Let \(\{v_n\}\subset\mathcal N_\lambda\) be a minimizing sequence and let \(v_n^*\)
be the Schwarz rearrangement of \(|v_n|\).
By the properties of the Schwarz rearrangement, one has
\[
    \|v_n^*\|_\lambda\le\|v_n\|_\lambda.
\]
It follows from \cite[Theorem~3.4]{MR1817225} and $(H_2)$ that
\[
    \int_{\R^N}h(|x|)|v_n^*|^p\,dx\ge \int_{\R^N}h(|x|)|v_n|^p\,dx.
\]

We now define the nonnegative radial functions \(w_n:=t_\lambda(v_n^*) v_n^*\in\mathcal N_\lambda\). Then
\[
    J_\lambda(w_n)
    =\frac{p-2}{2p} t_\lambda(v_n^*)^2\|v_n^*\|_\lambda^2
    \le \frac{p-2}{2p}\|v_n\|_\lambda^2=J_\lambda(v_n).
\]
Hence \(\{w_n\}\) is a bounded minimizing sequence in \(H^1_{\rm rad}\).
By passing to a subsequence if necessary, we may assume that 
\[
    w_n\rightharpoonup w\text{ in }H^1_{\rm rad}.
\]
Since \(2<p<2^*\), \(H^1_{\rm rad}(\R^N)\) compactly embeds into \(L^p(\R^N)\).
As a consequence,
\[
    w_n\to w\text{ in }L^p.
\]
Since \(h\) is bounded, we also have the convergence
\[
    \int_{\R^N}h(|x|)|w_n|^p\,dx
    \longrightarrow\int_{\R^N}h(|x|)|w|^p\,dx.
\]
Combining this with \eqref{eq:nehari-action-identity}, we obtain
\[
\int_{\R^N}h(|x|)|w|^p\,dx=\frac{2p}{p-2}d(\lambda)>0.
\]
Therefore the weak limit \(w\) is nonzero.
Since the functional \(u\mapsto\|u\|_\lambda^2\) is weakly lower semicontinuous on \(H^1(\R^N)\), we have
\[
    \|w\|_\lambda^2\le \int_{\R^N}h(|x|)|w|^p\,dx.
\]
Let \(t=t_\lambda(w)\le1\).
Then
\[
\begin{aligned}
    d(\lambda)&\le J_\lambda(tw)
    =\frac{p-2}{2p} t^2\|w\|_\lambda^2
    \le \frac{p-2}{2p}\|w\|_\lambda^2\\
    &\le \frac{p-2}{2p}\int_{\R^N}h(|x|)|w|^p\,dx=d(\lambda).
\end{aligned}
\]
The inequalities above are equalities, so \(t=1\) and \(d(\lambda)\) is attained by $w$.

Let \(J_\lambda(w)=d(\lambda)\) for a nonnegative radial \(w\in\mathcal N_\lambda\).
Set \(G_\lambda(u):=\|u\|_\lambda^2-\int_{\R^N}h(|x|)|u|^p\,dx\). Then
\[
    G_\lambda'(u)[u]=(2-p)\|u\|_\lambda^2<0
    \quad(u\in\mathcal N_\lambda).
\]
Since \(G_\lambda\) is of class \(C^2\), \(\mathcal N_\lambda\) is a manifold of class \(C^2\) and codimension one.
There exists a Lagrange multiplier \(\mu\in\mathbb R\) such that
\(J_\lambda'(w)=\mu G_\lambda'(w)\).
Then \(\mu G_\lambda'(w)[w]=J_\lambda'(w)[w]=G_\lambda(w)=0\),
so that we have \(\mu=0\) and \(J_\lambda'(w)=0\).
By the regularity argument of Lemma~\ref{lem:solution-decay-and-regularity} $(i)$, we may apply the strong maximum principle to conclude that \(w>0\) in \(\mathbb R^N\).
By the radial lemma in \cite{MR454365}, there exists \(C>0\) such that 
\[
|w(x)|\le C|x|^{-(N-1)/2}\,\,\text{for}\,\,|x|\ge1,
\]
which implies that \(\lim_{|x|\to\infty}w(x)=0\).

Let \(\xi\in T_w\mathcal N_\lambda=\ker G_\lambda'(w)\).
If \(\sigma:(-\delta,\delta)\to\mathcal N_\lambda\) is a \(C^2\) curve such that
\(\sigma(0)=w\) and \(\sigma'(0)=\xi\), then
\[
    0\le\left.\frac{d^2}{dt^2}J_\lambda(\sigma(t))\right|_{t=0}
    =J_\lambda''(w)[\xi,\xi],
\]
and
\[
    J_\lambda''(w)[w,w]=(2-p)\|w\|_\lambda^2<0.
\]
Since the Hessian is nonnegative on the codimension-one space \(T_w\mathcal N_\lambda\),
the full Morse index of \(w\) is at most one, hence exactly one.
By \cite[Theorem~2.1]{MR4880218}, it follows that \(w=u_\lambda\).
From $(i)$, for every \(u\in H^1(\R^N)\setminus\{0\}\),
\(\max_{t>0}J_\lambda(tu)\) is achieved at a unique \(t=t_\lambda(u)\).
For \(u\in\mathcal N_\lambda\), \(t_\lambda(u)=1\).
Taking the infimum over \(u\), we obtain the identity in $(ii)$.
\end{proof}

\section{Proof of Theorem~\ref{thm:analytic-solution-branch}}\label{sec:proof-analyticity}
This section is devoted to the proof of Theorem~\ref{thm:analytic-solution-branch}. Fix \(\lambda_0>0\) and \(0<\gamma<(p-2)\sqrt{\lambda_0}\), and set $$k_0:=\sqrt{\lambda_0},\quad
u_0:=u_{\lambda_0}.$$ 
The linearization of \eqref{eq:stationary-nls} at \(u_0\) is the operator
\[
    L_{\lambda_0}\colon
    W^{2,s}_{\rm rad}(\mathbb R^N)\cap H^2_{\rm rad}(\mathbb R^N)
    \rightarrow L^s_{\rm rad}(\mathbb R^N)\cap L^2_{\rm rad}(\mathbb R^N),\]
given by
\begin{equation}\label{eq:linearized-operator}
L_{\lambda_0}=-\Delta+\lambda_0-(p-1)h(|x|)u_0^{p-2}.
\end{equation}

\begin{proposition}\label{prop:002}
Assume that $(H_1)$--$(H_3)$ hold and $2<p<2+(2\theta+4)/N.$ 
For any \(g\in Y_{\gamma}\), the equation
\[
    L_{\lambda_0}u^*=u_0g
    \quad\text{in }\mathbb R^N
\]
has a unique solution
\(u^*\in W^{2,s}_{\rm rad}(\mathbb R^N)\cap H^2_{\rm rad}(\mathbb R^N)\).
Moreover,
\[
    \frac{u^*}{u_0}\in Z_{\gamma},
\]
and
\[
    \left\|\frac{u^*}{u_0}\right\|_{Z_{\gamma}}
    \le C\|g\|_{Y_{\gamma}},
\]
where \(C>0\) does not depend on \(g\).
\end{proposition}

\begin{proof}
Set \(V:=(p-1)h(|x|)u_0^{p-2}\). By Lemma~\ref{lem:solution-decay-and-regularity},
\(V\in L^\infty(\mathbb R^N)\) and \(V(x)\to0\) as \(|x|\to\infty\).
Note that 
\[
    -\Delta+k_0^2:
    W^{2,s}_{\rm rad}(\mathbb R^N)\cap H^2_{\rm rad}(\mathbb R^N)
    \rightarrow L^s_{\rm rad}(\mathbb R^N)\cap L^2_{\rm rad}(\mathbb R^N)
\]
is an isomorphism. By Rellich's theorem and the decay of $V$ at infinity, we obtain that \(L_{\lambda_0}\) is a compact perturbation of the isomorphism
\(-\Delta+k_0^2\). Thus it is a Fredholm operator with
\(\operatorname{ind} L_{\lambda_0}=0\). Radial nondegeneracy
makes its kernel trivial, so it is an
isomorphism. Since \(\omega_\gamma\ge1\) and \(u_0\in L^\infty\), this
gives the unique solution \(u^*\) and
\begin{equation}\label{eq:linearized-solution-estimate}
    \|u^*\|_{W^{2,s}}+\|u^*\|_{H^2}
    \le C\|g\|_{Y_{\gamma}}.
\end{equation}

Set
\[
    W:=\frac{u^*}{u_0},\quad
    V_0(r):=(p-2)h(r)u_0(r)^{p-2},\quad
    \mu_0(r):=r^{N-1}u_0(r)^2.
\]
Positivity and local \(C^2\)-regularity of \(u_0\) give
\(W\in W^{2,s}_{\rm loc}(\mathbb R^N)\).
Using the equation for \(u_0\), we obtain, almost everywhere for \(r>0\),
\begin{equation}\label{eq:linear-quotient-ode}
    -W''-\left(\frac{N-1}{r}+2\frac{u_0'}{u_0}\right)W'
    =g+V_0W,
\end{equation}
or equivalently
\begin{equation}\label{eq:quotient-divergence}
    -(\mu_0W')'=\mu_0(g+V_0W).
\end{equation}
In particular, \(\mu_0W'\) is locally absolutely continuous on \((0,\infty)\).

To justify integration from infinity, we first establish exponential decay
of \(u^*\). Put \(\delta:=(p-2)k_0\) and fix \(0<\alpha<k_0\).
Lemma~\ref{lem:solution-decay-and-regularity} gives \(V_0(r)\le Ce^{-\delta r}\) and
\[
    |e^{\alpha|\cdot|}u_0g|_2
    +|e^{\alpha|\cdot|}u_0g|_s
    \le C_\alpha\|g\|_{Y_{\gamma}}.
\]
For \(M>0\), set \(w_M(x):=e^{\alpha\min\{|x|,M\}}\). Testing
\(L_{\lambda_0}u^*=u_0g\) with \(w_M^2u^*\) and using
\(k_0^2-V-\alpha^2\ge \frac{k_0^2-\alpha^2}{2}>0\) outside a fixed ball, we deduce the standard
weighted energy estimate. The interior term is bounded by
\(C_\alpha|u^*|_2^2\), so Young's inequality and passage to the limit
\(M\to\infty\) give
\begin{equation}
    \|e^{\alpha|\cdot|}u^*\|_{H^1}
    \le C_\alpha\bigl(|u^*|_2
          +|e^{\alpha|\cdot|}u_0g|_2\bigr)
    \le C_\alpha\|g\|_{Y_{\gamma}}.
\end{equation}
Interior elliptic estimates on fixed-radius balls and a finite Sobolev
bootstrap, followed by the embedding \(W^{2,s}\hookrightarrow C^1\),
therefore give
\[
    |u^*(x)|+|\nabla u^*(x)|
    \le C_\alpha e^{-\alpha|x|}\|g\|_{Y_{\gamma}}
    \quad(0<\alpha<k_0).
\]

By Lemma~\ref{lem:solution-decay-and-regularity} and the Bessel asymptotics,
there exists a constant \(C_0>0\) such that, as $r\to\infty$,
\[
    u_0(r)=C_0r^{-(N-1)/2}e^{-k_0r}\bigl(1+o(1)\bigr),
\]
and
\[
\frac{u_0'(r)}{u_0(r)}=-k_0+O(r^{-1}).
\]
Since the preceding estimates hold for every \(\alpha\in(0,k_0)\),
we now choose \(\alpha\) such that \(k_0-\alpha<\delta\).
Then there exists \(R\ge2\) such that
\[
    |W(r)|\le Cr^{(N-1)/2}e^{(k_0-\alpha)r}
       \|g\|_{Y_{\gamma}}\,\,\text{for}\,\, r\ge R.
\]
This bound and Hölder's inequality yield
\[
    \|g\|_{L^1((R,\infty))}+\|V_0W\|_{L^1((R,\infty))}
    \le C\|g\|_{Y_{\gamma}}.
\]
Moreover,
\[
    \mu_0W'
    =r^{N-1}(u_0(u^*)'-u_0'u^*)\rightarrow0
    \quad(r\to\infty).
\]
Integrating \eqref{eq:quotient-divergence} from \(r\) to infinity now gives
\begin{equation}
    \mu_0(r)W'(r)
    =\int_r^\infty\mu_0(s)(g(s)+V_0(s)W(s))\,ds.
\end{equation}
Since \(\mu_0(r)=C_0^2e^{-2k_0r}\bigl(1+o(1)\bigr)\) as \(r\to\infty\), increasing \(R\) if necessary, we can assume that 
\[
\mu_0(r+t)/\mu_0(r)\le Ce^{-2k_0t},
\]
for \(r\ge R\), \(t\ge0\).
Consequently,
\begin{equation}\label{eq:quotient-derivative-bound}
    |W'(r)|\le C\int_0^\infty e^{-2k_0t}
       \bigl(|g(r+t)|+V_0(r+t)|W(r+t)|\bigr)\,dt.
\end{equation}
Fubini's theorem yields
\[
\|W'\|_{L^1((R,\infty))}\le C\|g\|_{Y_{\gamma}}.
\]
Thus \(b(g):=\lim_{r\to\infty}W(r)\) exists. Since
\(|W(R)|\le C\|u^*\|_{W^{2,s}}\), \eqref{eq:linearized-solution-estimate} gives
\begin{equation}\label{eq:quotient-tail-bound}
    |b(g)|+\sup_{r\ge R}|W(r)|\le C\|g\|_{Y_{\gamma}}.
\end{equation}

For \(m\in\{2,s\}\), set
\(L^m_R:=L^m((R,\infty);r^{N-1}\,dr)\). Since
\(\|F(\cdot+t)\|_{L^m_R}\le\|F\|_{L^m_R}\) for \(t\ge0\),
Minkowski's inequality gives
\[
    \left\|\int_0^\infty e^{-\sigma t}F(\cdot+t)\,dt\right\|_{L^m_R}
    \le \sigma^{-1}\|F\|_{L^m_R},\quad \sigma>0.
\]
For \(r\ge R\), \(\omega_\gamma(r)=e^{\gamma r}\) and
\(\omega_\gamma V_0\in L^m_R\) since \(\gamma<\delta\).
Multiplying \eqref{eq:quotient-derivative-bound} by \(\omega_\gamma(r)\)
and using \eqref{eq:quotient-tail-bound} together with the preceding
convolution estimate, we obtain
\begin{equation}
    \|\omega_\gamma W'\|_{L^m_R}
    \le C\|g\|_{Y_{\gamma}},\quad m\in\{2,s\}.
\end{equation}
Furthermore,
\[
    \omega_\gamma(r)(W(r)-b(g))
    =-\int_0^\infty e^{-\gamma t}
        (\omega_\gamma W')(r+t)\,dt.
\]
The same convolution estimate controls the zeroth-order term.
Equation~\eqref{eq:linear-quotient-ode} then controls the second derivative,
because \((N-1)/r+2u_0'/u_0\) is bounded on \([R,\infty)\).
Thus,
\[
    \|\omega_\gamma(W-b(g))\|_{L^m_R}
    +\|\omega_\gamma W'\|_{L^m_R}
    +\|\omega_\gamma W''\|_{L^m_R}
    \le C\|g\|_{Y_{\gamma}}\,\,\text{for}\,\, m\in\{2,s\}.
\]
The radial Hessian bound
\(|D^2W|\le C(|W''|+|W'|/r)\), together with the product rule and \eqref{eq:weight-derivatives}, gives the corresponding
\(W^{2,s}\cap H^2\) estimate for \(\omega_\gamma(W-b(g))\) outside \(B_R\).
On \(B_R\), the functions \(u_0^{-1}\) and \(\omega_\gamma\) have bounded
derivatives up to order two, so \eqref{eq:linearized-solution-estimate} and
\eqref{eq:quotient-tail-bound} give the interior estimate. Consequently,
\(W-b(g)\in X_{\gamma}\) and
\[
    |b(g)|+\|W-b(g)\|_{X_{\gamma}}
    \le C\|g\|_{Y_{\gamma}}.
\]
The decomposition is unique because \(\mathbb R\cap X_{\gamma}=\{0\}\).
\end{proof}

For \(k>0\), set \(\ell_k:=\log\zeta_k\).
For \(z\in Z_\gamma\) with \(\inf_{\mathbb R^N}z>0\), define
\begin{equation}\label{eq:transformed-operator}
    \mathcal F(k,z):=-\Delta z+2\nabla\ell_k\cdot\nabla z+\bigl(\Delta\ell_k-|\nabla\ell_k|^2+k^2\bigr)z
    -h(|x|)\zeta_k(|x|)^{-(p-2)}z^{p-1}.
\end{equation}
Set \(u:=\zeta_k^{-1}z\).
By Lemma~\ref{lem:weighted-spaces} $(i)$ and \eqref{eq:bessel-tail}, we obtain that \(u\) is positive in \(H^1_{\rm rad}(\mathbb R^N)\).
A direct computation shows that
\[
    \mathcal F(k,z)
    =\zeta_k\bigl(-\Delta u+k^2u-h(|x|)u^{p-1}\bigr)
\]
in the sense of distributions.
Since \(\zeta_k>0\), \(u\) solves \eqref{eq:stationary-nls} with
\(\lambda=k^2\) if and only if \(\mathcal F(k,z)=0\).

\begin{lemma}\label{lem:transformed-operator-analyticity}
Assume that $(H_1)$--$(H_3)$ hold and \(2<p<2+(2\theta+4)/N\).
Fix \(k_0>0\) and \(0<\gamma<(p-2)k_0\).
Let \(z_0\in Z_\gamma\) satisfy \(\inf_{\mathbb R^N}z_0>0\).
Then there exists an open neighborhood
\(U\subset(0,\infty)\times Z_\gamma\) of \((k_0,z_0)\) such that \(\mathcal F:U\to Y_\gamma\) is real analytic.
\end{lemma}

\begin{proof}
Choose \(\alpha\in(\gamma/(p-2),k_0)\) and a complex disk \(D\) centered
at \(k_0\) such that \(\operatorname{Re}k>\alpha\) on \(\overline D\).
Since \(\frac{N-2}{2}\ge0\), the function \(K\) is zero-free in the right
half-plane. More precisely, its zeros can occur only when
\(\operatorname{Re}z<0\) by \cite{MR2723248}.
By continuity and compactness, we may shrink \(D\) so that
\(\zeta_k(r)\) is nonzero on \(\overline D\times[1,2]\).
For each \(r>0\), we take the branches of \(\log\Phi_k(r)\) and
\(\log\zeta_k(r)\) that are holomorphic on \(D\) and real on \(D\cap\mathbb R\). In the complexification, the square
\(|\nabla\ell_k|^2\) means \(\sum_j(\partial_j\ell_k)^2\).

For \(r\ge2\), the Bessel equation gives
\[
    \Delta\ell_k-|\nabla\ell_k|^2+k^2
    =-\frac{\Delta\Phi_k}{\Phi_k}+k^2=0,
\]
and
\[
 h\zeta_k^{-(p-2)}=h\Phi_k^{p-2}.
\]
Thus \(\Delta\ell_k-|\nabla\ell_k|^2+k^2\) is compactly supported in
\(\overline B_2\).
The uniform Bessel asymptotics
(see \cite{MR2723248}), together with
compactness on \(B_2\), yield the estimates
\[
    |\nabla\ell_k|_{\infty}
    +\|\Delta\ell_k-|\nabla\ell_k|^2+k^2\|_{Y_\gamma}\le C,
\]
and
\[
    |h(r)\zeta_k(r)^{-(p-2)}|\le Ce^{-(p-2)\alpha r}
    \,\,\text{for}\,\,r\ge2.
\]
Both estimates hold uniformly for \(k\in D\).
Moreover, \(h\zeta_k^{-(p-2)}\) is uniformly bounded
on \(B_2\) as well.
Since \(\gamma<(p-2)\alpha\), the functions
\(\omega_\gamma h\zeta_k^{-(p-2)}\) are dominated by a function in
\(L^2\cap L^s\), uniformly for \(k\in D\).
Pointwise Cauchy estimates therefore give Taylor series converging in
\(L^\infty\), \(Y_\gamma\), and \(Y_\gamma\) for
\(\nabla\ell_k\), \(\Delta\ell_k-|\nabla\ell_k|^2+k^2\), and
\(h\zeta_k^{-(p-2)}\), respectively.
Their restrictions to \(J:=D\cap\mathbb R\) are real analytic.

The weighted derivative estimates and the continuous multiplication map
\(Y_{\gamma}\times Z_{\gamma}\to Y_{\gamma}\) show that the linear
terms in \(\mathcal F\) are real analytic on \(J\times Z_{\gamma}\).
To treat the nonlinear term, let
\[
    z_0=c_0+\phi_0,\quad c_0\in\mathbb R,\quad
    \phi_0\in X_{\gamma}.
\]
Thus \(\lim_{|x|\to\infty}z_0(x)=c_0>0\).
For \(G(t)=t^{-1}\) or \(G(t)=t^{p-1}\), the first two derivatives are
bounded on \([\inf z_0,\sup z_0]\). The weighted chain rule, including
\[
    D^2G(z_0)=G'(z_0)D^2\phi_0
       +G''(z_0)\nabla\phi_0\otimes\nabla\phi_0,
\]
and the boundedness of \(\nabla\phi_0\) give
\begin{equation}\label{eq:weighted-composition}
    G(z_0)-G(c_0)\in X_{\gamma},\quad
    z_0^{-1},\,z_0^{p-1}\in Z_{\gamma}.
\end{equation}
Because \(Z_{\gamma}\hookrightarrow L^\infty\) and \(Z_{\gamma}\)
is a Banach algebra, there is a sufficiently small open neighborhood
\(\mathcal U\) of \(z_0\), consisting of functions with positive infimum,
on which the binomial series
\[
    z^{p-1}
    =z_0^{p-1}\sum_{n=0}^\infty
      \binom{p-1}{n}\bigl[z_0^{-1}(z-z_0)\bigr]^n
\]
converges absolutely and locally uniformly in \(Z_{\gamma}\).
Hence \(z\mapsto z^{p-1}\) is real analytic on \(\mathcal U\).
Multiplication by \(h\zeta_k^{-(p-2)}\) then gives a real analytic map
into \(Y_\gamma\), so \(\mathcal F\) is real analytic on
\(U:=J\times\mathcal U\).
\end{proof}

Set
\[
    z_0:=\zeta_{k_0}u_0.
\]
By Lemma~\ref{lem:solution-decay-and-regularity} $(iii)$--$(iv)$, we have
\[
    z_0\in Z_{\gamma},\quad \inf_{\mathbb R^N}z_0>0.
\]
Differentiating \eqref{eq:transformed-operator}
with respect to \(z\) yields
\begin{equation}
\begin{aligned}
    \mathcal A_0\xi :=D_z\mathcal F(k_0,z_0)[\xi]
    &=-\Delta \xi +2\nabla\ell_{k_0}\cdot\nabla \xi\\
    &\quad+\bigl(\Delta\ell_{k_0}-|\nabla\ell_{k_0}|^2+k_0^2\bigr)\xi
       \\ & \quad -(p-1)h(|x|)\zeta_{k_0}^{-(p-2)}z_0^{p-2}\xi,\quad \xi\in Z_{\gamma}.
\end{aligned}
\end{equation}
It follows from Lemma~\ref{lem:transformed-operator-analyticity} that $\mathcal A_0$
is a bounded linear operator from \(Z_{\gamma}\) to \(Y_{\gamma}\). 
Next we prove that $\mathcal A_0$ is an isomorphism.

\begin{lemma}\label{lem:linearized-operator-isomorphism} Assume that $(H_1)$--$(H_3)$ hold and $2<p<2+(2\theta+4)/N.$
The operator \(\mathcal A_0\) is an isomorphism from \(Z_{\gamma}\) to \(Y_{\gamma}\).
\end{lemma}

\begin{proof}
Since \(\ell_{k_0}=\ln\zeta_{k_0}\), we deduce that
\[
\begin{aligned}
    -\zeta_{k_0}\Delta\bigl(\zeta_{k_0}^{-1}\xi\bigr)
    &=-\zeta_{k_0}\left[
        \zeta_{k_0}^{-1}\Delta\xi
        +2\nabla\zeta_{k_0}^{-1}\cdot\nabla\xi
        +\xi\Delta\zeta_{k_0}^{-1}
      \right]\\
    &=-\Delta\xi
      +2\nabla\ell_{k_0}\cdot\nabla\xi
      +\bigl(\Delta\ell_{k_0}-|\nabla\ell_{k_0}|^2\bigr)\xi.
\end{aligned}
\]
Combining this with \(z_0=\zeta_{k_0}u_0\) yields 
\begin{equation}\label{eq:conjugated-linearization}
\begin{aligned}
\zeta_{k_0}L_{\lambda_0}\bigl(\zeta_{k_0}^{-1}\xi\bigr)
    &=-\zeta_{k_0}\Delta\bigl(\zeta_{k_0}^{-1}\xi\bigr)
      +k_0^2\xi
      -(p-1)h(|x|)u_0^{p-2}\xi\\
    &=-\Delta\xi
+2\nabla\ell_{k_0}\cdot\nabla\xi
      +\bigl(\Delta\ell_{k_0}-|\nabla\ell_{k_0}|^2+k_0^2\bigr)\xi
      -(p-1)h(|x|)\zeta_{k_0}^{-(p-2)}z_0^{p-2}\xi\\
    &=\mathcal A_0\xi,\quad \xi\in Z_{\gamma},
\end{aligned}
\end{equation}
where \(L_{\lambda_0}\) is given by \eqref{eq:linearized-operator}.

{\em Step 1.} Let \(\xi\in Z_{\gamma}\) satisfy \(\mathcal A_0\xi=0\). By Lemma~\ref{lem:weighted-spaces}, we have
\[
|\xi|_{\infty}+|\nabla\xi|_{\infty} \le C\|\xi\|_{Z_{\gamma}}.
\]
By the definition of \(\zeta_{k_0}^{-1}\) and \eqref{eq:bessel-tail}, we have $
\zeta_{k_0}^{-1}\in H^1(\mathbb R^N).$
Set \(u^*:=\zeta_{k_0}^{-1}\xi\).
Thus
\[
\begin{aligned}
    \|u^*\|_{H^1} &\le |\xi|_{\infty}\|\zeta_{k_0}^{-1}\|_{H^1}
        +|\nabla\xi|_{\infty}|\zeta_{k_0}^{-1}|_2\\
    &\le C\|\xi\|_{Z_{\gamma}}.
\end{aligned}
\] 
\eqref{eq:conjugated-linearization} implies that \(L_{\lambda_0}u^*=0\) in
the sense of distributions. By $(H_1)$--$(H_3)$ and Lemma~\ref{lem:solution-decay-and-regularity} $(i)$, we have \((p-1)h(|x|)u_0^{p-2}\in L^\infty(\mathbb R^N)\). Thus
\[
-\Delta u^*=-k_0^2u^*+(p-1)h(|x|)u_0^{p-2}u^* \in L^2(\mathbb R^N).
\]
Elliptic regularity yields \(u^*\in H^2_{\rm rad}(\mathbb R^N)\). By \cite[Theorem~2.1]{MR4880218}, $u^*=0$, which implies $\xi=0$.

{\em Step 2.} Let \(f\in Y_{\gamma}\).
It follows from \eqref{eq:weighted-composition} that
\begin{equation}\label{eq:reference-profile-inverse}
    z_0^{-1}\in Z_{\gamma}.
\end{equation}
Set \(g:=z_0^{-1}f\). By \eqref{eq:reference-profile-inverse} and Lemma~\ref{lem:weighted-spaces} $(ii)$, we have
\begin{equation}\label{eq:rescaled-source-bound}
    g\in Y_{\gamma}, \quad \|g\|_{Y_{\gamma}}\le C\|f\|_{Y_{\gamma}}.
\end{equation}
By Proposition~\ref{prop:002}, there exists a unique solution
\(u^*\in W^{2,s}_{\rm rad}(\mathbb R^N)\cap H^2_{\rm rad}(\mathbb R^N)\) satisfying
\[
L_{\lambda_0}u^*=u_0g.\]
Moreover, \(u^*/u_0\in Z_{\gamma}\) and
\begin{equation}\label{eq:weighted-quotient-bound}
    \left\|\frac{u^*}{u_0}\right\|_{Z_{\gamma}}
    \le C\|g\|_{Y_{\gamma}}.
\end{equation}
We define \(\xi:=\zeta_{k_0}u^*=z_0\,u^*/u_0\).
In view of Lemma~\ref{lem:weighted-spaces} $(ii)$ and the fact that
\(z_0\in Z_{\gamma}\), we infer that \(\xi\in Z_{\gamma}\). By \eqref{eq:conjugated-linearization},
\[
    \mathcal A_0\xi=\zeta_{k_0}L_{\lambda_0}u^*=z_0g=f.
\]
Applying Lemma~\ref{lem:weighted-spaces} $(ii)$ together with
\eqref{eq:rescaled-source-bound} and \eqref{eq:weighted-quotient-bound}, we obtain
\[
\|\xi\|_{Z_{\gamma}} \le C\|z_0\|_{Z_{\gamma}} \left\|\frac{u^*}{u_0}\right\|_{Z_{\gamma}}\le C\|f\|_{Y_{\gamma}}.
\]
This completes the proof.
\end{proof}

\begin{proof}[Proof of Theorem~\ref{thm:analytic-solution-branch}]
Fix \(\lambda_0>0\) and \(0<\gamma<(p-2)\sqrt{\lambda_0}\) and set
\[
    k_0:=\sqrt{\lambda_0},\quad
    u_0:=u_{\lambda_0},\quad
    z_0:=\zeta_{k_0}u_0.
\]
By Lemma~\ref{lem:solution-decay-and-regularity}, we obtain $z_0\in Z_\gamma$ and $\inf z_0>0.$ In view of Lemmas~\ref{lem:transformed-operator-analyticity}
and~\ref{lem:linearized-operator-isomorphism}, it follows from the
analytic implicit function theorem that, on some open interval
\(I\subset(0,\infty)\) containing \(k_0\), there exists a real analytic
map \(k\mapsto z_{k^2}\in Z_\gamma\), with \(z_{k_0^2}=z_0\), such that
\(\mathcal F(k,z_{k^2})=0\) for all \(k\in I\). 
Moreover, \(\widetilde u_k:=\zeta_k^{-1}z_{k^2}\) is a positive and radially symmetric solution of \eqref{eq:stationary-nls} with \(\lambda=k^2\).

We claim that the map 
\[
k\mapsto\zeta_k^{-1}\in H^1\cap W^{1,\infty}(\mathbb{R}^N)
\]
is real analytic on $I$.
Let \(\alpha\) and \(D\) be as in the proof of Lemma~\ref{lem:transformed-operator-analyticity}. By \cite[Section~2.1]{MR4498309}, \(K\) is holomorphic on \(\mathbb{C}\setminus(-\infty,0]\). Thus, for any fixed \(r>0\), the map \(k\mapsto\Phi_k(r)\) is analytic on \(D\). 

By the definition of \(\zeta_k\) given after \eqref{eq:radial-cutoff}, we have
\[
    \zeta_k(r)^{-1}=
    \begin{cases}
        1,&0\le r\le1,\\
        \displaystyle\frac{\Phi_k(r)}{(1-\eta(r))\Phi_k(r)+\eta(r)},&1<r<2,\\
        \Phi_k(r),&r\ge2.
    \end{cases}
\]
Noting that \((1-\eta(r))\Phi_{k_0}(r)+\eta(r)\) is positive on \([1,2]\),
by continuity and compactness we may shrink \(D\) so that
\[
\inf_{\substack{k\in\overline D, 1\le r\le2}}
    \bigl|(1-\eta(r))\Phi_k(r)+\eta(r)\bigr|>0.
\]

By \cite[Appendix~A]{MR4894885}, $K^{\prime}(z)$ is holomorphic on $\mathbb{C}\backslash (-\infty, 0]$, which implies that for any fixed \(r>0\), the map \(k\mapsto\Phi_k'(r)\) is holomorphic on \(D\). Using the definition of $\eta$ given in \eqref{eq:radial-cutoff}, we obtain
\[
    \nabla\zeta_k^{-1}(x)=
    \begin{cases}
        0,&|x|\le1,\\
        \displaystyle
        \frac{\eta(|x|)\Phi_k'(|x|)
            +\eta'(|x|)\Phi_k(|x|)(\Phi_k(|x|)-1)}
            {\bigl((1-\eta(|x|))\Phi_k(|x|)+\eta(|x|)\bigr)^2}
        \frac{x}{|x|},&1<|x|<2,\\
        \displaystyle\Phi_k'(|x|)\frac{x}{|x|},&|x|\ge2.
    \end{cases}
\]
Thus, we conclude that $$k\mapsto(\zeta_k^{-1}(x),\nabla\zeta_k^{-1}(x))$$ is holomorphic on \(D\)
for any fixed \(x\in\mathbb R^N\).
By continuity and compactness, we obtain
\[
    |\zeta_k^{-1}(x)|+|\nabla\zeta_k^{-1}(x)|\le C,
    \quad (k,x)\in\overline D\times\overline B_2,
\]
where $B_2=\{x\in\mathbb{R}^N: |x|<2\}$.

By \cite[Section~1]{MR3668093}
and the compactness of \(\overline D\), there exists \(C>0\) such that
\[
    |\Phi_k(r)|+|\Phi_k'(r)|
    \le Cr^{-(N-1)/2}e^{-\operatorname{Re}k\,r}
    \le Ce^{-\alpha r},\quad r\ge2,\quad k\in D.
\]
Thus, for \((k,x)\in D\times\mathbb R^N\), we have
\[
    \begin{aligned}
    |\zeta_k^{-1}(x)|+|\nabla\zeta_k^{-1}(x)|
    &\le
    \begin{cases}
        C,& |x|\le2,\\
        |\Phi_k(|x|)|+|\Phi_k'(|x|)|,& |x|>2
    \end{cases}\\
    &\le Ce^{-\alpha|x|}.
    \end{aligned}
\]

For \(0<R<\operatorname{dist}(k_0,\partial D)\) and a nonnegative integer \(n\),
Cauchy's integral formula gives
\[
\begin{aligned}
    &\frac{1}{n!}\left(
        \left|\left.\partial_s^n\zeta_s^{-1}(x)\right|_{s=k_0}\right|
        +\left|\left.\partial_s^n\nabla\zeta_s^{-1}(x)\right|_{s=k_0}\right|
    \right)\\
    \le & R^{-n}\max_{|s-k_0|=R}
        \bigl(|\zeta_s^{-1}(x)|+|\nabla\zeta_s^{-1}(x)|\bigr)
    \le CR^{-n}e^{-\alpha|x|}.
\end{aligned}
\]
Taking \(L^2\) and \(L^\infty\) norms, we obtain
\[
    \frac1{n!}\left(
        \left\|\left.\partial_s^n\zeta_s^{-1}\right|_{s=k_0}\right\|_{H^1}
        +\left\|\left.\partial_s^n\zeta_s^{-1}\right|_{s=k_0}\right\|_{W^{1,\infty}}
    \right)
    \le CR^{-n}
\]
for any nonnegative integer \(n\).
Thus the series
\[
    \sum_{n=0}^{\infty}\frac{(k-k_0)^n}{n!}
       \left.\partial_s^n\zeta_s^{-1}\right|_{s=k_0}
\]
converges in \(H^1\cap W^{1,\infty}\) to \(\zeta_k^{-1}\) for \(|k-k_0|<R\),
and hence \(k\mapsto\zeta_k^{-1}\) is real analytic on \(I\cap(k_0-R,k_0+R)\).

If \(v\in H^1\cap W^{1,\infty}\) and \(z\in Z_\gamma\), then by Lemma~\ref{lem:weighted-spaces} $(i)$, a direct computation yields 
\begin{equation}
    \|vz\|_{H^1}+|vz|_\infty
    \le C\bigl(\|v\|_{H^1}+\|v\|_{W^{1,\infty}}\bigr)\|z\|_{Z_\gamma}.
\end{equation}
Thus the pointwise multiplication \((v,z)\mapsto vz\) is a continuous
bilinear map into \(H^1\cap L^\infty\).
Hence the map
\[
k\mapsto\widetilde u_k=\zeta_k^{-1}z_{k^2}\in H^1(\mathbb R^N)\cap L^\infty(\mathbb R^N)
\]
is real analytic on $I$.

In view of Lemma~\ref{lem:nehari-minimization} $(ii)$ and \cite[Theorem~2.1]{MR4880218}, we may apply
\cite[Lemma~5.20]{HajaiejSong2023} 
to obtain that \(\lambda\mapsto u_\lambda\) is of class \(C^1\) from
\((0,\infty)\) to \(H^1_{\rm rad}(\mathbb R^N)\). As in the proof of Proposition~\ref{prop:002}, \(L_{\lambda_0}\) is a compact
perturbation of \(-\Delta+\lambda_0\) as an operator from \(H^1_{\rm rad}\)
to \(H^{-1}_{\rm rad}\).
By \cite[Theorem~2.1]{MR4880218}, $u_0$ is non-degenerate, which implies that \(L_{\lambda_0}:H^1_{\rm rad}\to H^{-1}_{\rm rad}\) is an isomorphism. Since both \(u_\lambda\) and \(\widetilde u_{\sqrt{\lambda}}\) converge to
\(u_0\) in \(H^1_{\rm rad}\) as \(\lambda\to\lambda_0\), the implicit function theorem yields \(u_\lambda=\widetilde u_{\sqrt{\lambda}}\)
near \(\lambda_0\).
Since \(\lambda_0>0\) was arbitrary and 
\(\lambda\mapsto\sqrt{\lambda}\) is real analytic on \((0,\infty)\), \[
\lambda\mapsto u_\lambda\in H^1(\R^N)\cap L^\infty(\R^N)
\]
is real analytic on \((0,\infty)\). This completes the proof.
\end{proof}

\section{Proof of Theorems~\ref{thm:discrete-exceptional-masses} and \ref{thm:orbital-stability} }\label{sec:proof-exceptional-masses}
In this section, we prove Theorems~\ref{thm:discrete-exceptional-masses} and \ref{thm:orbital-stability}. For each \(\lambda>0\), let \(u_\lambda\) denote the
unique positive radial solution of \eqref{eq:stationary-nls} with Morse index one. Set
\[
    q(\lambda):=|u_\lambda|_2^2, \quad e(\lambda):=E(u_\lambda).
\]
\begin{lemma}
\label{lem:mass-energy-analyticity}Assume that $(H_1)$--$(H_3)$ hold and $2<p<2+\frac{2\theta+4}{N}.$
The scalar functions $q(\lambda)$ and $ e(\lambda)$ are real analytic on \((0,\infty)\).
\end{lemma}

\begin{proof}
Notice that
\[
    u\mapsto \int_{\mathbb R^N}|u|^2\,dx, \quad u\mapsto \int_{\mathbb R^N}|\nabla u|^2\,dx
\]
are continuous quadratic maps on \(H^1(\mathbb R^N)\), hence are analytic. Combining this with
Theorem~\ref{thm:analytic-solution-branch}, we obtain that $q(\lambda)$ and $\int_{\mathbb R^N}|\nabla u_\lambda|^2\,dx$ are
real analytic on \((0,\infty)\).

Testing \eqref{eq:stationary-nls} with \(u_\lambda\), we have
\[
    \int_{\mathbb R^N}|\nabla u_\lambda|^2\,dx = -\lambda q(\lambda)
        + \int_{\mathbb R^N}h(|x|)u_\lambda^p\,dx,
\]
which implies
\[
\begin{aligned}
    e(\lambda) &= \frac12 \int_{\mathbb R^N}|\nabla u_\lambda|^2\,dx
        - \frac1p \int_{\mathbb R^N}h(|x|)u_\lambda^p\,dx \\
    &= \left(\frac12-\frac1p\right)\int_{\mathbb R^N}|\nabla u_\lambda|^2\,dx
        - \frac{\lambda}{p}q(\lambda).
\end{aligned}
\]
Thus \(e(\lambda)\) is real analytic.
\end{proof}

\begin{lemma}
\label{lem:mass-limit-at-zero}
Assume that $(H_1)$--$(H_3)$ hold and $2<p<2+\frac{2\theta+4}{N}$. Then
$ \lim_{\lambda\rightarrow 0^{+}}q(\lambda)=0.$
\end{lemma}

\begin{proof}
Write $k:=\sqrt{\lambda}.$ Choose $\phi$ satisfying
\[
    0\le \phi\in C_c^\infty(\R^N)\setminus\{0\},\quad\operatorname{supp}\phi\subset\{y\in\R^N:1\le |y|\le2\},
\]
and define
\[
    v_k(x):=\phi(k x).
\]
Thus
\[
    \int_{\R^N}|\nabla v_k|^2\,dx=k^{2-N}\int_{\R^N}|\nabla\phi|^2\,dy,
\]
and
\[
    \lambda\int_{\R^N}v_k^2\,dx=k^2\int_{\R^N}\phi(k x)^2\,dx=k^{2-N}\int_{\R^N}\phi^2\,dy,
\]
which implies that
\begin{equation}\label{eq:trial-norm-upper-bound}
    \int_{\R^N}\bigl(|\nabla v_k|^2+\lambda v_k^2\bigr)\,dx\le Ck^{2-N}.
\end{equation}
Moreover,
\[
\begin{aligned}
    \int_{\R^N}h(|x|)|v_k|^p\,dx&=k^{-N}\int_{\R^N}h\left(\frac{|y|}{k}\right)\phi(y)^p\,dy.
\end{aligned}
\]

For \(0<k<1\) and \(y\in\operatorname{supp}\phi\), we have $\frac{|y|}{k}\ge1.$ Hence \eqref{eq:radial-weight-lower-bound}
yields
\[
    h\left(\frac{|y|}{k}\right) \ge h(1)\left(\frac{|y|}{k}\right)^\theta = h(1)k^{-\theta}|y|^\theta.
\]
This implies that
\begin{equation}\label{eq:trial-nonlinearity-lower-bound}
\begin{aligned}
    \int_{\R^N}h(|x|)|v_k|^p\,dx &\ge h(1)k^{-N-\theta} \int_{\{1\le |y|\le2\}}|y|^\theta\phi(y)^p\,dy\\
    &\ge h(1)2^\theta\left(\int_{\R^N}\phi(y)^p\,dy\right) k^{-N-\theta} \ge Ck^{-N-\theta},
\end{aligned}
\end{equation}
where \(C>0\) is independent of \(k\).

Since \(v_k\in H^1(\R^N)\setminus\{0\}\), it follows from Lemma~\ref{lem:nehari-minimization} $(ii)$ that
\[
    J_\lambda(u_\lambda)\le\max_{t>0}J_\lambda(tv_k).
\]
A straightforward computation shows that
\[
    \max_{t>0}J_\lambda(tv_k)=\frac{p-2}{2p}\frac{\left(\int_{\R^N}(|\nabla v_k|^2+\lambda v_k^2)\,dx\right)^{\frac{p}{p-2}}}{ \left(\int_{\R^N}h(|x|)|v_k|^p\,dx\right)^{\frac{2}{p-2}}}.
\]
Combining this with \eqref{eq:trial-norm-upper-bound} and \eqref{eq:trial-nonlinearity-lower-bound}, we obtain
\begin{equation}\label{eq:small-frequency-action-bound}
    J_\lambda(u_\lambda) \le C k^{ \frac{2p-Np+2N+2\theta}{p-2} }.
\end{equation}

Since \(u_\lambda\in\mathcal N_\lambda\), we obtain
\[
\begin{aligned}
    J_\lambda(u_\lambda) &=\frac12\int_{\R^N}\bigl(|\nabla u_\lambda|^2+\lambda u_\lambda^2\bigr)\,dx
        -\frac1p\int_{\R^N}h(|x|)u_\lambda^p\,dx\\
    &=\left(\frac12-\frac1p\right)\int_{\R^N}h(|x|)u_\lambda^p\,dx=\frac{p-2}{2p}\int_{\R^N}h(|x|)u_\lambda^p\,dx.
\end{aligned}
\]
Combining this with \eqref{eq:small-frequency-action-bound}, we obtain
\[
    \int_{\R^N}h(|x|)u_\lambda^p\,dx\le Ck^{\frac{2p-Np+2N+2\theta}{p-2}}.
\]
Since
\[
    k^2q(\lambda)\le \int_{\R^N}|\nabla u_\lambda|^2\,dx+k^2q(\lambda)=\int_{\R^N}h(|x|)u_\lambda^p\,dx,
\]
we obtain
\[
    q(\lambda)\le Ck^{-2}k^{\frac{2p-Np+2N+2\theta}{p-2}}=Ck^{\frac{4+2\theta-N(p-2)}{p-2}}.
\]
Noting that $ p<2+\frac{2\theta+4}{N}$, we have $ \frac{4+2\theta-N(p-2)}{p-2}>0.$ Hence
$ \lim_{\lambda\rightarrow 0^+}q(\lambda)=0.$
\end{proof}

\begin{lemma}
\label{lem:mass-divergence-at-infinity}
Assume that $(H_1)$--$(H_3)$ hold and $2<p<2+\frac{2\theta+4}{N}$. Then $\lim_{\lambda\to+\infty}q(\lambda)=+\infty.$
\end{lemma}

\begin{proof}
By the definition of \(\mathcal N_\lambda\), we have
\begin{equation}\label{eq:nehari-gradient-mass-bounds}
    \int_{\R^N}|\nabla u_\lambda|^2\,dx\le \int_{\R^N}h(|x|)u_\lambda^p\,dx,
        \quad \lambda q(\lambda)\le \int_{\R^N}h(|x|)u_\lambda^p\,dx.
\end{equation}
It follows from the Gagliardo--Nirenberg inequality that
\[
    |u_\lambda|_p^p \le C |\nabla u_\lambda|_2^{\frac{N(p-2)}2} |u_\lambda|_2^{p-\frac{N(p-2)}2}.
\]

Since \(h\in L^\infty([0,\infty))\), we have
\begin{equation*}
    \int_{\R^N}h(|x|)u_\lambda^p\,dx
        \le C \left(\int_{\R^N}|\nabla u_\lambda|^2\,dx\right)^{\frac{N(p-2)}4} q(\lambda)^{\frac p2-\frac{N(p-2)}4}.
\end{equation*}
Combining this with \eqref{eq:nehari-gradient-mass-bounds}, we have
\[
    \int_{\R^N}h(|x|)u_\lambda^p\,dx
        \le C \left(\int_{\R^N}h(|x|)u_\lambda^p\,dx\right)^{\frac{N(p-2)}4} q(\lambda)^{\frac p2-\frac{N(p-2)}4},
\]
and hence
\begin{equation*}
    \left(\int_{\R^N}h(|x|)u_\lambda^p\,dx\right)^{1-\frac{N(p-2)}4}
        \le C q(\lambda)^{\frac p2-\frac{N(p-2)}4}.
\end{equation*}
Combining this with \eqref{eq:nehari-gradient-mass-bounds}, we obtain
\[
    \bigl(\lambda q(\lambda)\bigr)^{1-\frac{N(p-2)}4}
        \le \left(\int_{\R^N}h(|x|)u_\lambda^p\,dx\right)^{1-\frac{N(p-2)}4}
        \le C q(\lambda)^{\frac p2-\frac{N(p-2)}4}.
\]
Therefore
\[
    \lambda^{1-\frac{N(p-2)}4} \le C q(\lambda)^{\frac{p-2}{2}}.
\]

Noting that \(2<p<2+\frac4N\), we conclude that
\[
    q(\lambda)\ge C\lambda^{\frac{4-N(p-2)}{2(p-2)}}\to+\infty,\quad \text{as}\ \lambda\to+\infty.
\]
\end{proof}

\begin{proof}[Proof of Theorem~\ref{thm:discrete-exceptional-masses}]
By Lemmas~\ref{lem:mass-energy-analyticity}, \ref{lem:mass-limit-at-zero} and~\ref{lem:mass-divergence-at-infinity}, the function \(q:(0,\infty)\to(0,\infty)\)
is proper and nonconstant. Note that \[e'(\lambda)=\langle E'(u_\lambda),\partial_\lambda
u_\lambda\rangle=-\lambda\int_{\mathbb R^N}u_\lambda\partial_\lambda
u_\lambda\,dx=-\frac{\lambda}{2}q'(\lambda).\] Thus we can apply
\cite[Theorem~1.3]{WuTangAnalyticBranches} to complete the proof.
\end{proof}

\begin{proof}[Proof of Theorem \ref{thm:orbital-stability}]
Let \(u\) be a positive normalized ground state of
\eqref{eq:stationary-nls} on \(S_c\) with Lagrange multiplier \(\lambda\in\mathbb R\).
We have \(E(u)<0\) by \cite[Lemma~2.2]{MR4880218}.
Testing \eqref{eq:stationary-nls} with \(u\), we obtain
\[
\lambda c
=\int_{\R^N}h(|x|)|u|^p\,dx-|\nabla u|_2^2=\frac{p-2}{p}\int_{\R^N}h(|x|)|u|^p\,dx-2E(u)>0,
\]
and hence \(\lambda>0\).
By \cite[Lemmas~2.6 and~2.8]{MR4880218}, \(u\) is radially symmetric and has Morse
index one. Thus \(u=u_\lambda\) by \cite[Theorem~2.1]{MR4880218}.

For $c>0$, let
\[
    \mathcal M_c:=
    \{e^{i\vartheta}v:\vartheta\in\mathbb R,\ 
      v\text{ is a normalized ground state of \eqref{eq:stationary-nls}  on }S_c\}.
\]
By \cite[Remark~1.3]{MR4880218}, $\mathcal M_c$ is weakly stable by
the flow of \eqref{eq:time-dependent-nls}.

By Lemmas~\ref{lem:mass-energy-analyticity}, \ref{lem:mass-limit-at-zero} and~\ref{lem:mass-divergence-at-infinity},
the mass function $q:(0,\infty)\to(0,\infty)$ is real analytic,
nonconstant and proper. Thus, for each $c>0$, the set $
\{\lambda>0:q(\lambda)=c\}$
is finite. By \cite[Lemma~2.6]{MR4880218}, every real normalized ground state
on \(S_c\) is positive up to a change of sign. Consequently, there exist finitely
many distinct positive normalized ground states
$u_{\lambda_1},\ldots,u_{\lambda_k}$ such that
\[
\mathcal M_c=\bigcup_{j=1}^k\mathcal G_{u_{\lambda_j}}.
\]

If $k=1$, the conclusion follows immediately
from the weak stability of $\mathcal M_c$.
If $k\geq2$, since the sets $\mathcal G_{u_{\lambda_j}}$
are compact and pairwise disjoint, we have $
\operatorname{dist}_{H^1}
(\mathcal G_{u_{\lambda_j}},\mathcal M_c\setminus\mathcal G_{u_{\lambda_j}})
>0$
for $j=1,\ldots,k$. 
By Stuart~\cite[p.~370]{MR2465996}, the orbital stability of each standing wave
\(e^{i\lambda_j t}u_{\lambda_j}\) follows from the weak stability of \(\mathcal M_c\).
\end{proof}

\subsection*{Acknowledgments} 
C. Wu is supported by NSFC (No. 12071266).

\end{document}